\documentclass[12pt,leqno]{amsart}
\usepackage[a4paper,margin=28mm]{geometry}
\usepackage[T1]{fontenc}
\usepackage{lmodern}
\usepackage{amsmath,amssymb,amsthm,mathtools}
\usepackage{array,enumitem}
\usepackage[expansion=false]{microtype}
\usepackage{tikz}
\usepackage{float}
\usepackage[hidelinks]{hyperref}
\hypersetup{pdftitle={A disconnected flip graph for 24 points in general position in R4}}

\newtheorem{theorem}{Theorem}[section]
\newtheorem{proposition}[theorem]{Proposition}
\newtheorem{lemma}[theorem]{Lemma}
\newtheorem{corollary}[theorem]{Corollary}
\theoremstyle{definition}
\newtheorem{remark}[theorem]{Remark}
\numberwithin{equation}{section}

\newcommand{\R}{\mathbb R}
\newcommand{\Z}{\mathbb Z}
\newcommand{\cU}{\mathcal U}
\newcommand{\cK}{\mathcal K}
\newcommand{\cT}{\mathcal T}
\DeclareMathOperator{\conv}{conv}
\DeclareMathOperator{\relint}{relint}
\DeclareMathOperator{\sgn}{sgn}
\DeclareMathOperator{\vol}{vol}
\newcommand{\ri}{\relint\conv}
\newcommand{\abs}[1]{\lvert#1\rvert}
\title[Disconnected flip graph for 24 points]{A disconnected flip graph for $24$ points\\
in general position in $\mathbb R^4$}

\author[Osamu Fujino]{Osamu Fujino}
\author[Hiroshi Sato]{Hiroshi Sato}
\address{Department of
Mathematics, Graduate School of Science,
Kyoto University, Kyoto 606-8502, Japan}
\email{fujino@math.kyoto-u.ac.jp}
\address{Department of Applied Mathematics,
Faculty of Science, Fukuoka University,
8-19-1, Nanakuma, Jonan-ku, Fukuoka 814-0180, Japan}
\email{hirosato@fukuoka-u.ac.jp}

\date{2026/12/28, version 0.11}

\begin{document}

\begin{abstract}
We construct a set of $24$ points in general position in $\mathbb R^4$
for which both the flip graph and its induced subgraph on
triangulations using all the points are disconnected.
For every $n\geq 24$, this phenomenon occurs on a nonempty
open set of $n$-point configurations in general position.

In one triangulation of the $24$ points, we single out $36$
four-dimensional simplices that together use all $24$ points
as vertices. A single geometric criterion shows that no
sequence of flips can remove any of these simplices and that
no regular triangulation contains them all.
Symmetry reduces the verification of this criterion to
$38$ cases, which can be checked by hand.
\end{abstract}

\maketitle

\section{Introduction}\label{sec:intro}

Can the flip graph of a finite point set in dimension three or four
be disconnected? Can a point set in general position have a
disconnected flip graph?
Santos raised these questions separately in
\cite[Introduction]{San05}. Here we consider them together in
dimension four.

Starting from the Fujino–Sato conjecture on projectivizations of toric varieties raised in \cite{FS25}, we studied the interplay between discrete geometry and toric birational geometry in \cite{FS26a,FS26b,FS26}. As an application, in \cite{FS26} we constructed a set of $31$ lattice points in $\mathbb{R}^4$ with a disconnected flip graph by studying elementary contractions of toric fivefolds. That 31-point configuration and its triangulation enjoy high symmetry and a rich structure, but the points are not in general position. Seamons \cite{Sea26} gave an example with 31 points in general position in $\mathbb{R}^4$.

For a comprehensive background on triangulations and flips, we refer the reader to \cite{DRS10}. In particular, Chapter~7 provides an extensive survey of explicit constructions exhibiting non-regularity and disconnected flip graphs.

Let $P$ be a finite point set affinely spanning $\R^4$. A \emph{triangulation}
of $P$ is a geometric triangulation of $\conv(P)$ with vertices in $P$.
We say that it is \emph{full} if every point of $P$ is a vertex of the
triangulation. The \emph{flip graph} of $P$ has all triangulations of
$P$ as its vertices. Two triangulations are joined by an edge if they
differ by a geometric bistellar flip. In particular, flips inserting
or deleting a vertex are allowed. The points are fixed throughout,
and we do not identify triangulations under symmetries.

We say that $P$ is in \emph{general position} if any five points of
$P$ are affinely independent. We use the Euclidean topology on the
space of ordered configurations.

\begin{theorem}\label{thm:main}
There exists a nonempty open set $\cU\subset(\R^4)^{24}$ of
configurations in general position such that every $P\in\cU$
satisfies the following conditions.
\begin{enumerate}[label=\textup{(\roman*)},leftmargin=*]
\item\label{it:exist}
There is a full triangulation $T$ of $P$ with $252$ maximal simplices.
It contains a pure four-dimensional subcomplex $K$ with vertex set
$P$ and $36$ maximal simplices.
\item\label{it:stay}
Every triangulation obtained from $T$ by a sequence of flips
contains $K$.
\item\label{it:regular}
No regular triangulation of $P$ contains $K$.
\end{enumerate}
Consequently, both the flip graph of $P$ and its induced subgraph on
full triangulations are disconnected. The connected component of $T$
is the same in both graphs and contains no regular triangulation.
\end{theorem}

The convex hull in our construction has $15$ vertices. The other
nine points lie in its interior. We can add arbitrarily many points
inside a suitable open ball in $\R^4$ without losing properties \ref{it:stay} and \ref{it:regular} of Theorem~\ref{thm:main}.

\begin{corollary}\label{cor:more}
For every integer $n\geq 24$, there is a nonempty open set
$\cU_n\subset(\R^4)^n$ of configurations in general position for
which both flip graphs are disconnected. In each graph some
connected component contains no regular triangulation.
\end{corollary}

We explain how the number $24$ arises. Put
\[
 E=\{(0,0),(1,0),(0,1),(-1,-1)\}\subset\R^2
 \quad\text{and}\quad
 E^\ast=E\setminus\{(0,0)\}.
\]
The $31$-point configuration of \cite{FS26} is
$(E\times E)\cup 2(E\times E)$.
Apart from the origin, it consists of two layers of $15$ points
each. To see the structure of each layer, write
\[
 (E\times E)\setminus\{(0,0,0,0)\}
 =
 (E^\ast\times E^\ast)
 \sqcup (E^\ast\times\{(0,0)\})
 \sqcup (\{(0,0)\}\times E^\ast).
\]
The first set is a $3\times 3$ grid, and the other two sets
consist of three points each on the coordinate planes
$\R^2\times\{(0,0)\}$ and $\{(0,0)\}\times\R^2$, respectively.

In each layer of the $31$-point configuration, the six points
on the coordinate planes are the barycenters of the three rows
and the three columns of the grid.
In our construction, we omit the origin and place only three
points on each of the two coordinate planes.
Together with the two $3\times 3$ grids, this gives
$9+9+3+3=24$ points.
We choose new coordinates that preserve the cyclic symmetries
of the two grids and make all six points on the coordinate
planes vertices of the convex hull.
We then perturb this configuration into general position.

The key to our proof is a single geometric criterion
that yields both \ref{it:stay} and \ref{it:regular}
of Theorem~\ref{thm:main}.
Unlike in \cite{FS26}, we do 
not use toric geometry here and give a proof using arguments that are as elementary as possible. 
The idea of preserving a subcomplex under flips occurs in
\cite[Theorem~3.6]{San06}. For the argument using the first flip that removes
a maximal simplex of $K$, see \cite[Lemma~2]{Sea26}.
We found the construction with the aid of a computer.
The proof of Theorem~\ref{thm:main} can be checked by hand.

In Section~\ref{sec:obstruction} we give the intersection criterion.
In Section~\ref{sec:geometry} we construct $T$ and $K$.
Section~\ref{sec:check} verifies the criterion, and
Section~\ref{sec:proofs} completes the proofs.
Appendix~\ref{sec:app} gives the boundary calculation and an explicit
realization by lattice points.

\subsection*{AI disclosure}
The authors used ChatGPT and Gemini to help develop mathematical
arguments, identify relevant references, and draft and revise
the manuscript. They also used these tools to help write the
verification code in \cite{FSflip24}. 

The authors take full responsibility for the correctness,
originality, and integrity of this work.

\subsection*{Acknowledgments}
The first author was partially supported by JSPS KAKENHI Grant Number JP23K20787. The second author was partially supported by JSPS KAKENHI Grant Number JP24K06679.

\section{An obstruction to flips and regularity}\label{sec:obstruction}

We identify a simplex $S$ 
with its vertex set and write $\conv(S)$ for
its geometric realization. A list of maximal simplices specifies
the simplicial complex consisting of these simplices and all their
faces. If $K$ is a pure four-dimensional complex, we denote the set of
its maximal simplices by $\cK$.

\subsection{Flips on six points}
Let $P\subset\R^4$ be in general position.
Recall that a \emph{circuit} is a minimally affinely dependent set.
Any five points are affinely independent and any six are dependent.
Thus the circuits of $P$ are precisely its six-element subsets.
For such a subset $C$, the unique affine dependence up to scaling
partitions $C$ into two sets $C_+$ and $C_-$ according to the signs of
the coefficients. In particular,
\[
 \ri(C_+)\cap\ri(C_-)\ne\varnothing.
\]
This is the \emph{Radon partition} of $C$.
By \cite[Lemma~1.13]{San06}, $C$ has exactly two
triangulations, whose respective sets of maximal simplices are 
\[
 \left\{C\setminus\{a\}\ \middle|\ a\in C_+\right\}
 \quad\text{and}\quad
 \left\{C\setminus\{a\}\ \middle|\ a\in C_-\right\}.
\]
A flip replaces one of these collections by the other, leaving all
other maximal simplices unchanged
(see \cite[Section~1]{San00}).
Since $C$ spans $\R^4$, there is no additional link to consider.
This description includes the case in which one part is a singleton.

We will use the following simple observation. \emph{Every proper
subset of $C$ is a face of at least one of the two triangulations.}
Indeed, given $X\subsetneq C$, choose $a\in C\setminus X$.
Then $X$ is a face of $C\setminus\{a\}$.

\subsection{The intersection criterion}
A triangulation is \emph{regular} if it is induced by the lower
facets of a lifting $p\mapsto(p,\omega_p)$ for a choice of real
heights $\omega_p$. Points not used by the triangulation may be
lifted strictly above the lower hull.

\begin{lemma}\label{lem:criterion}
Let $P$ be a set of at least six points in general position in $\R^4$
and let $K$ be a nonempty pure four-dimensional subcomplex of a
triangulation of $P$. For $S\in\cK$ and $q\in P\setminus S$, put
$C=S\cup\{q\}$. Suppose that for each such pair $(S,q)$ there exist
\[
 W\in\cK,\qquad W\not\subseteq C,\qquad
 \varnothing\ne X\subsetneq C,\qquad \varnothing\ne Y\subseteq W
\]
such that
\begin{equation}\label{eq:intersection}
 X\cap Y=\varnothing
 \quad\text{and}\quad
 \ri(X)\cap\ri(Y)\ne\varnothing.
\end{equation}
Then every flip from a triangulation containing $K$ preserves $K$.
Moreover, no regular triangulation of $P$ contains $K$.
\end{lemma}

\begin{proof}
Suppose that a flip removes $S\in\cK$ from a triangulation containing
$K$. Its circuit is $C=S\cup\{q\}$ for some $q\notin S$. Since
$W\not\subseteq C$, the simplex $W$ occurs both before and after the flip.
On the other hand, $X$ occurs at least once, by the observation above.
Thus $X$ and $Y$ are faces of the same triangulation, contrary to
\eqref{eq:intersection}.

We next prove the assertion about regularity. For a height vector
$\omega$ and $S\in\cK$, let $\ell_S$ be the affine function on $\R^4$
whose value at $p\in S$ is $\omega_p$. If some regular triangulation
contains $K$, then we can choose $\omega$ such that
\begin{equation}\label{eq:heights}
 \ell_S(q)<\omega_q
 \qquad(S\in\cK,\ q\in P\setminus S).
\end{equation}
We show that these strict linear inequalities are incompatible.

For each pair $(S,q)$ in \eqref{eq:heights}, consider the
equation $\ell_S(q)=\omega_q$ in the space of heights.
Writing $q=\sum_{r\in S}\lambda_r r$ with
$\sum_{r\in S}\lambda_r=1$, we see that this equation
is equivalent to
$\sum_{r\in S}\lambda_r\omega_r=\omega_q$.
Since the affine dependence on $C=S\cup\{q\}$ is unique
up to scaling, the hyperplane defined by this equation
depends only on $C$.
Moreover, all six coefficients are nonzero, so distinct
six-element sets give distinct hyperplanes.

Fix a height vector $\omega^0$ satisfying \eqref{eq:heights},
and choose a general height vector $\omega^1$ for which
at least one of these inequalities is reversed.
Consider the line segment
\[
 \omega(t)=(1-t)\omega^0+t\omega^1
 \qquad (0\leq t\leq 1).
\]
As the heights vary, so do the affine functions $\ell_S$.
We stop at the first value of $t$ for which equality holds
in \eqref{eq:heights} for some pair $(S,q)$.
At this point, we have
\[
 \ell_S(q)\leq\omega_q
 \qquad(S\in\cK,\ q\in P\setminus S),
\]
with equality for at least one pair $(S,q)$.
Since $\omega^1$ is general, the line segment avoids
the intersection of any two distinct such hyperplanes.
Thus all the equalities at the stopping point come from
a single six-element set $C$. 

Let $\omega$ denote the height vector at the stopping point.
Fix a pair $(S,q)$ for which equality holds in
\eqref{eq:heights}.
Then $\ell_S(p)=\omega_p$ for every $p\in C=S\cup\{q\}$.
Choose $W$, $X$, and $Y$ as in the hypothesis for this pair. 
Since $W \not\subseteq C$, we have $W \cup \{p\} \neq C$ for every $p \in P \setminus W$, so the inequality $\ell_W(p) < \omega_p$ in \eqref{eq:heights} remains strict for all $p \in P \setminus W$.
It follows that the affine function $f=\ell_S-\ell_W$ satisfies
\[
 f\geq 0\ \text{on }C,\qquad
 f>0\ \text{on }C\setminus W,\qquad
 f\leq 0\ \text{on }W.
\]
We claim that $X\not\subseteq W$.
Indeed, if $X\subseteq W$, then both $X$ and $Y$ would
be faces of the simplex $W$.
Since $X\cap Y=\varnothing$, their convex hulls would
be disjoint, contrary to \eqref{eq:intersection}.
Hence $X$ contains at least one vertex in $C\setminus W$. 
Thus $f$ is strictly positive on $\ri(X)$
and nonpositive on $\conv(Y)$. This contradicts
\eqref{eq:intersection}.
\end{proof}

\begin{remark}\label{rem:star}
There is a useful special case of Lemma~\ref{lem:criterion}.
Write $C=C_+\sqcup C_-$ for the Radon partition, with $q\in C_-$.
If $C_+$ is contained in a simplex $W\in\cK$ with $W\not\subseteq C$,
then we may take $X=C_-$ and $Y=C_+$.
We will use this observation in $33$ of the $38$ cases.
\end{remark}

\section{The configuration and its triangulation}\label{sec:geometry}

In this section we construct the triangulation $T$ and the
subcomplex $K$ in Theorem~\ref{thm:main}\,\ref{it:exist}.
We start with a symmetric configuration $P^0$ of $24$ points
and perturb it in two steps to obtain a configuration
in general position.
The symmetry of $P^0$ will allow us to reduce the verification
of the intersection criterion to $38$ cases in
Section~\ref{sec:check}.

\subsection{Two grids and six points on the coordinate planes}
All indices $i,j$ are taken modulo three.
Let $g\colon\R^2\to\R^2$ be the linear map given by
$g(x,y)=(-y,x-y)$.
Recall from the introduction that
$E^\ast=\{(1,0),(0,1),(-1,-1)\}$.
The map $g$ cyclically permutes these three points
in the order shown. 
We have $g^3=\operatorname{id}_{\R^2}$ and $\det(g)=1$.
Set
\[
 a_i=g^i(5,3),\qquad b_i=g^i(5,4),\qquad c_i=g^i(4,3).
\]
In $\R^4=\R^2\oplus\R^2$ put
\[
 h_i=(a_i,0),\qquad   v_j=(0,a_j),\qquad 
 t_{ij}=(b_i,b_j),\qquad u_{ij}=(c_i,c_j).
\]
These are the $24$ points of $P^0$. We call the $t_{ij}$ the
\emph{outer grid} and the $u_{ij}$ the \emph{inner grid}.
The subscripts give the row and column in the respective grids.
We keep the same names for the points after perturbation.
When it is necessary to distinguish a label $r$ from its position,
we write $p_r$ for the latter.

We define three linear automorphisms $\rho$, $\sigma$, and
$\tau$ of $\R^4=\R^2\oplus\R^2$ by
\[
 \rho(\xi,\eta)=(g(\xi),\eta),\qquad
 \sigma(\xi,\eta)=(\xi,g(\eta)),\qquad
 \tau(\xi,\eta)=(\eta,\xi)
\]
for $\xi,\eta\in\R^2$. 
Thus $\rho$ advances the row index by one and sends $h_i$ to $h_{i+1}$,
whereas $\sigma$ advances the column index by one and sends $v_j$
to $v_{j+1}$. The involution $\tau$ interchanges $h_i$ and $v_i$
and transposes both grids. The group
\[
 G=\langle\rho,\sigma,\tau\rangle
 \simeq ((\Z/3\Z)\times(\Z/3\Z))\rtimes\Z/2\Z
\]
has order $18$. Its elements preserve $P^0$ and have determinant one. 
The three $G$-orbits in $P^0$ are the outer grid,
the inner grid, and the set of six points on the two
coordinate planes.

\subsection{The simplices}
In lists of simplices we write the vertices in succession.
In particular, put
\[
 U=h_0\,h_1\,t_{10}\,u_{00}\,u_{02},
 \qquad
 V=h_0\,t_{10}\,t_{11}\,u_{00}\,u_{10}.
\]
The simplex $U$ has two vertices on the first coordinate plane and one
on the outer grid, whereas $V$ has one vertex on that plane and
two on the outer grid. Both have two vertices on the inner grid.
Since $G$ preserves the outer grid, $U$ and $V$ lie in
distinct $G$-orbits.
Moreover, both orbits have size $18$.
Indeed, any element of $G$ stabilizing $U$ or $V$ belongs
to $\langle\rho,\sigma\rangle$, since both simplices contain
vertices of the form $h_i$ but none of the form $v_j$.
Every nonidentity element of this subgroup acts on the inner
grid in cycles of length three and hence cannot preserve
a two-element subset of the inner grid. 
Let $K$ be the complex generated by the $36$ simplices in
\[
 \cK=G U\sqcup G V.
\]
The $G$-translates of $U$ alone use all $24$ points, since
$U$ meets each of the three $G$-orbits in $P^0$.

For an ordered five-tuple $s=(r_0,r_1,r_2,r_3,r_4)$ put
\[
 d(s)=\det(p_{r_1}-p_{r_0},p_{r_2}-p_{r_0},
           p_{r_3}-p_{r_0},p_{r_4}-p_{r_0}).
\]
For the moment all determinants are evaluated on $P^0$.
Take the $G$-orbits of the $15$ simplices of Table~\ref{tab:cells}
and add the three central simplices
\begin{equation}\label{eq:central}
 h_0\,h_1\,h_2\,v_i\,v_{i+1}\qquad(i=0,1,2).
\end{equation}
We denote this collection by $\cT^0$. It has $249+3=252$ members.
Each central simplex has $\abs{d(s)}=1083$.
The simplices $U$ and $V$ occur in rows $8$ and $11$, respectively.
The $249$ noncentral simplices form a $G$-invariant set.
However, $\cT^0$ itself is not $G$-invariant, since $\tau$
sends each of the three central simplices to a simplex
outside $\cT^0$. 

\begin{table}[H]
\caption{The noncentral simplices of $\cT^0$ up to $G$.
The last five entries record the oriented facets obtained by omitting
the vertices in the order shown. They are used only in
Appendix~\ref{sec:app}, Section~\ref{sec:boundary}.}\label{tab:cells}
\centering\small
\begin{tabular}{@{}|r l| r r | *{5}{r}|@{}}
\hline
 & $s$ & $\abs{Gs}$ & $d(s)$ & \multicolumn{5}{c|}{Signed facet indices}\\
\hline
1 & $h_0\,h_1\,v_0\,v_1\,u_{11}$ & 9 & $-57$ & $-2$ & $3$ & $-2$ & $3$ & $-1$ \\
2 & $h_0\,h_1\,v_0\,u_{10}\,u_{11}$ & 18 & $159$ & $17$ & $18$ & $13$ & $-3$ & $2$ \\
3 & $h_0\,h_1\,t_{00}\,t_{01}\,t_{02}$ & 6 & $-504$ & $-35$ & $19$ & $-4$ & $-4$ & $-4$ \\
4 & $h_0\,h_1\,t_{00}\,t_{01}\,u_{00}$ & 18 & $99$ & $36$ & $-21$ & $6$ & $-5$ & $4$ \\
5 & $h_0\,h_1\,t_{00}\,u_{00}\,u_{02}$ & 18 & $89$ & $37$ & $-27$ & $-12$ & $-6$ & $5$ \\
6 & $h_0\,h_1\,t_{10}\,t_{11}\,u_{00}$ & 18 & $-126$ & $-22$ & $29$ & $-9$ & $8$ & $-7$ \\
7 & $h_0\,h_1\,t_{10}\,t_{11}\,u_{10}$ & 18 & $63$ & $21$ & $-30$ & $11$ & $-10$ & $7$ \\
8 & $h_0\,h_1\,t_{10}\,u_{00}\,u_{02}$ & 18 & $-106$ & $-28$ & $31$ & $12$ & $9$ & $-8$ \\
9 & $h_0\,h_1\,t_{10}\,u_{10}\,u_{12}$ & 18 & $29$ & $27$ & $-34$ & $-13$ & $-11$ & $10$ \\
10 & $h_0\,t_{00}\,t_{20}\,u_{20}\,u_{22}$ & 18 & $102$ & $-39$ & $-37$ & $28$ & $-25$ & $24$ \\
11 & $h_0\,t_{10}\,t_{11}\,u_{00}\,u_{10}$ & 18 & $-18$ & $39$ & $33$ & $-32$ & $30$ & $-29$ \\
12 & $h_0\,v_0\,t_{11}\,u_{00}\,u_{01}$ & 18 & $-198$ & $-33$ & $-31$ & $-17$ & $15$ & $0$ \\
13 & $h_0\,v_0\,t_{11}\,u_{01}\,u_{11}$ & 18 & $-11$ & $34$ & $32$ & $-18$ & $0$ & $-15$ \\
14 & $h_0\,t_{00}\,t_{01}\,t_{20}\,u_{20}$ & 18 & $-162$ & $-38$ & $26$ & $-24$ & $22$ & $-20$ \\
15 & $h_0\,t_{00}\,t_{20}\,t_{22}\,u_{22}$ & 18 & $-162$ & $38$ & $-36$ & $-26$ & $25$ & $-23$ \\
\hline
\end{tabular}
\end{table}

\subsection{The boundary tetrahedra}
Orient each member of $\cT^0$ positively. In the boundary of the
resulting chain all tetrahedra cancel in pairs except for $48$,
each of which occurs with multiplicity one in absolute value.
We give the calculation in Section~\ref{sec:boundary} of the appendix.

We describe these $48$ tetrahedra geometrically.
In coordinates $(x,y,z,w)$ the following inequalities hold on $P^0$.
The first column lists all the points where equality holds.
\[
\begin{array}{|l|l|}
\hline
 \text{Points of equality}&\text{Supporting inequality}\\
\hline
 h_0\,t_{00}\,t_{01}\,t_{02} & x\leq 5\\
 h_0\,t_{20}\,t_{21}\,t_{22} & 4x-3y\leq 11\\
 h_0\,t_{00}\,t_{01}\,t_{20}\,t_{21} & 21x-14y-2z+6w\leq 63\\
\hline
\end{array}
\]
For example, in the last row the maxima of $21x-14y$ and $-2z+6w$
on the outer grid are $49$ and $14$, respectively. On the inner grid
they are $42$ and $12$. Of the six points on the coordinate planes,
only $h_0$ gives equality.

The first two rows give two orbits of six tetrahedra each.
The third gives $18$ pyramids over parallelograms, each divided into
two tetrahedra. More precisely, for fixed $i,j$ put
\[
 A=t_{ij},\quad B=t_{i,j+1},\quad C=t_{i+1,j},\quad D=t_{i+1,j+1}.
\]
Since $A+D=B+C$, these points form a parallelogram with diagonals
$AD$ and $BC$. It is the common base of two boundary pyramids with
apices $h_{i+1}$ and $v_{j+1}$. Both use the diagonal $AD$.
For example, the last row above corresponds to $(i,j)=(2,0)$
and the apex $h_0$. This accounts for all $12+2\cdot18=48$
tetrahedra.

\subsection{Changing three diagonals}\label{sec:diagonals}
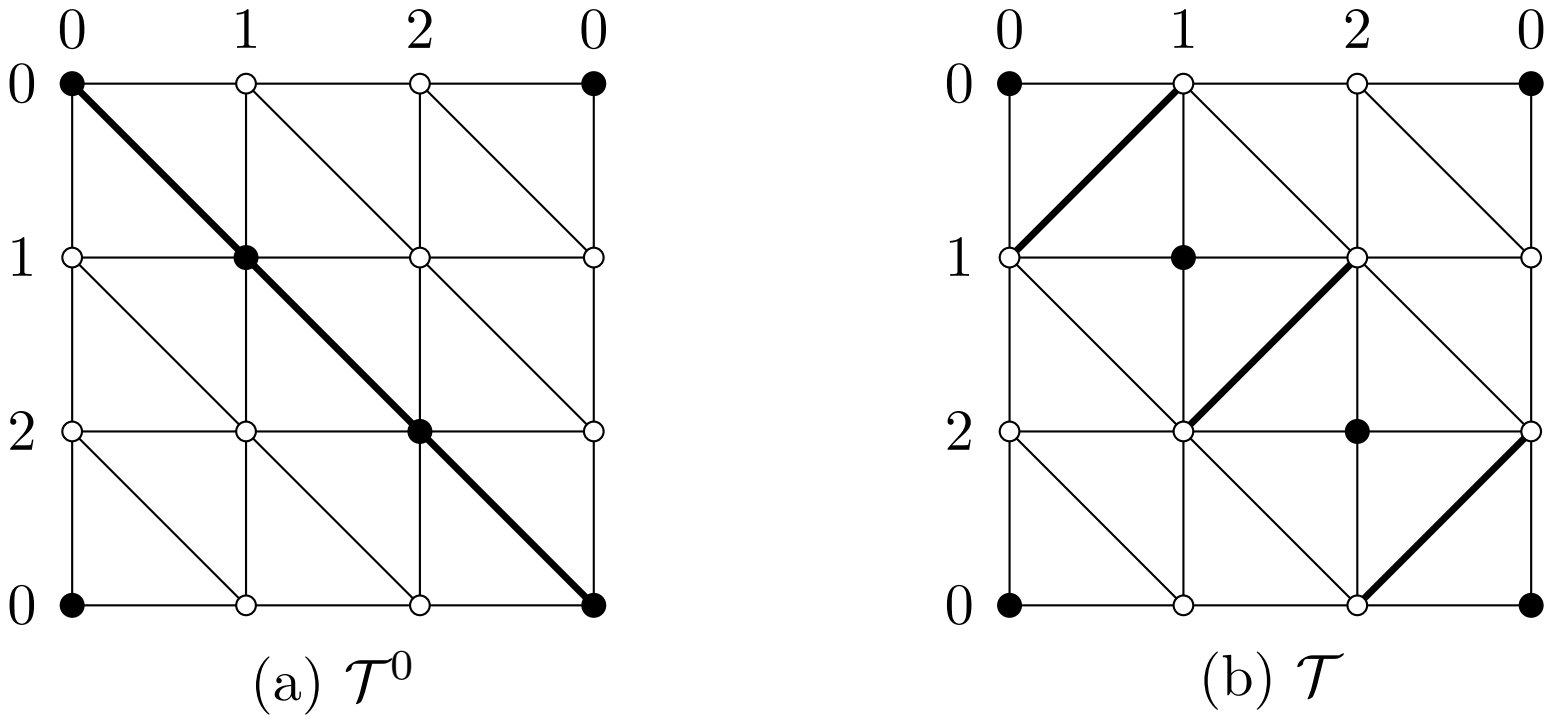
\begin{figure}[H]
\centering
\begin{tikzpicture}[x=1.15cm,y=-1.15cm,font=\small]
\foreach \shift/\stage in {0/0,6.2/1}{
  \begin{scope}[xshift=\shift cm]
    \foreach \i in {0,1,2,3}{
      \draw[thin] (0,\i)--(3,\i) (\i,0)--(\i,3);
      \pgfmathtruncatemacro{\idx}{mod(\i,3)}
      \node[left] at (-.08,\i) {$\idx$};
      \node[above] at (\i,-.08) {$\idx$};
    }
    \foreach \i in {0,1,2}{
      \foreach \j in {0,1,2}{
        \ifnum\i=\j
          \ifnum\stage=1
            \draw[line width=1.3pt] (\j+1,\i)--(\j,\i+1);
          \else
            \draw[line width=1.3pt] (\j,\i)--(\j+1,\i+1);
          \fi
        \else
          \draw[thin] (\j,\i)--(\j+1,\i+1);
        \fi
      }
    }
    \foreach \i in {0,1,2,3}{
      \foreach \j in {0,1,2,3}{
        \pgfmathtruncatemacro{\diag}{mod(\i-\j+3,3)}
        \ifnum\diag=0
          \fill (\j,\i) circle (2.35pt);
        \else
          \draw[fill=white] (\j,\i) circle (1.85pt);
        \fi
      }
    }
    \ifnum\stage=0
      \node[below] at (1.5,3.14) {$(\mathrm{a})\ \cT^0$};
    \else
      \node[below] at (1.5,3.14) {$(\mathrm{b})\ \cT$};
    \fi
  \end{scope}
}
\end{tikzpicture}
\caption{The nine parallelograms of the outer grid, drawn schematically.
The point in row $i$ and column $j$ is $t_{ij}$. Row $0$ and column
$0$ are repeated to show the cyclic indexing. The three diagonals
in bold are changed. The solid dots are the points to be rescaled.}
\label{fig:grid}
\end{figure}

The same diagonal must be chosen in the two pyramids with a common
base. To see how this choice affects the $4$-simplices, let
$a\in\{h_{i+1},v_{j+1}\}$.
Rows $14$ and $15$ of Table~\ref{tab:cells}, together with their
translates, give the pair
\[
 a\,u_{ij}\,A\,D\,B,\qquad a\,u_{ij}\,A\,D\,C .
\]
The two $4$-simplices above are obtained from the triangles
$ABD$ and $ACD$ by taking pyramids twice, first with apex $a$
and then with apex $u_{ij}$.
Their union is therefore
\[
 \conv\{a,u_{ij},A,B,C,D\},
\]
which is the join of the segment $[a,u_{ij}]$ and the
parallelogram. 
When $i=j$, we replace this pair by
\begin{equation}\label{eq:swap}
 a\,u_{ij}\,B\,C\,A,\qquad a\,u_{ij}\,B\,C\,D .
\end{equation}
When $i\ne j$, we leave the pair unchanged.
Thus we change six pairs of simplices, two for each of the three
diagonals in Figure~\ref{fig:grid}. Denote the new collection by
$\cT$. None of the $36$ simplices of $\cK$ is affected.

On $P^0$ each new simplex is nondegenerate, since we have simply
triangulated the same four-dimensional join using the other diagonal.
For the two choices of $a$, the joins have the common facet
$\conv\{u_{ij},A,B,C,D\}$. They induce the same change of
triangulation on this facet, with opposite boundary orientations.
Hence the interior cancellations are preserved. On the outer boundary
only the six pyramids with $i=j$ are changed.

\subsection{Moving the points}
We now explain the choice of diagonals. Replace $t_{00},t_{11},t_{22}$
by $(1-\delta)t_{00},(1-\delta)t_{11},(1-\delta)t_{22}$, respectively,
where $0<\delta<1$. Keep all the other points fixed and denote the
new configuration by $P^\delta$.
For $Z\in\{A,B,C,D\}$ let $e_Z$ be $1$ if $Z$ is one of the three
points to be moved, and $0$ otherwise. Put $s_Z=1-\delta e_Z$.

First consider the diagonal $AD$. The original supporting hyperplane
of the pyramid does not contain the origin, so there is a unique
linear form $\ell$ taking the value $1$ at $a,s_AA,s_DD,s_BB$.
Since $C=A+D-B$, it follows that
\begin{align*}
 \ell(s_CC)-1
 &=s_C\bigl(\ell(A)+\ell(D)-\ell(B)\bigr)-1
 =s_C\left(\frac{1}{s_A}+\frac{1}{s_D}
             -\frac{1}{s_B}\right)-1\\
 &=s_C\left(\frac{1}{s_A}+\frac{1}{s_D}
             -\frac{1}{s_B}-\frac{1}{s_C}\right).
\end{align*}
Since $e_Z\in\{0,1\}$, we have
\[
 \frac{1}{s_Z}
 =\frac{1}{1-\delta e_Z}
 =1+\frac{\delta}{1-\delta}e_Z
 \qquad (Z\in\{A,B,C,D\}).
\]
Substituting this into the preceding equality, we obtain
\[
 \ell(s_CC)-1
 =\frac{s_C\delta}{1-\delta}
 (e_A+e_D-e_B-e_C).
\]
The same formula with $B$ and $C$ interchanged treats the other
tetrahedron. For $i\ne j$, exactly one of $B,C$ is moved and neither
$A$ nor $D$ is moved. 
Thus the expression $e_A+e_D-e_B-e_C$ is $-1$.  
For $i=j$, it is $2$, but using the diagonal
$BC$ instead of $AD$ reverses its sign. In either case the omitted
vertex lies strictly on the inner side of the chosen tetrahedron.
All other strict inequalities persist for sufficiently small $\delta$.

\begin{proposition}\label{prop:realization}
For every sufficiently small $\delta>0$, there exists an open
neighborhood $\mathcal N_\delta\subset(\R^4)^{24}=\R^{96}$ of
$P^\delta$ such that for every configuration $P\in\mathcal N_\delta$
in general position in $\R^4$, the collection $\cT$ is the set of
maximal simplices of a full triangulation $T_P$ of $P$, and the
vertices of $\conv(P)$ are precisely the points $h_i$, $v_j$,
and $t_{ij}$.
\end{proposition}

\begin{proof} 
Let $\delta>0$ be small enough that all simplex determinants in $\cT$
retain their signs and the $48$ boundary tetrahedra are strictly
supporting. Both conditions persist on some open neighborhood
$\mathcal N_\delta$ of $P^\delta$, so the oriented boundary
calculation remains valid on $\mathcal N_\delta$.

Let $P\in\mathcal N_\delta$ be a configuration in general position.
For $x\in\R^4$ off the tetrahedral faces, let $m(x)$ be the number of
members of $\cT$ whose convex hulls (evaluated at $P$) contain $x$.
When $x$ crosses an interior tetrahedron at a general point,
$m(x)$ does not change, since the two incident simplices lie on
opposite sides. Any two general points of $\operatorname{int}\conv(P)$
can be joined by a polygonal path crossing one such face at a time
and missing all faces of dimension at most two. Indeed, distinct
tetrahedra lie in distinct hyperplanes by general position. Hence
$m(x)$ is constant at general interior points. Crossing a boundary
tetrahedron from the outside increases $m(x)$ from zero to one.
It follows by closedness that the simplices in $\cT$ cover
$\conv(P)$, and their interiors are pairwise disjoint.

Finally, if two distinct simplices meet, a weakly separating
hyperplane contains their intersection. It contains at most four
points of $P$, which are affinely independent. The two faces in
that hyperplane therefore meet in the convex hull of their common
vertices, proving the face-to-face property. All 24 points occur in $\cT$, so $\cT$ is the set of maximal simplices of a full triangulation $T_P$ of $P$. Moreover, precisely the stated 15 points occur in its boundary tetrahedra.
\end{proof}

\section{Why the 36 simplices persist}\label{sec:check}

We verify the hypothesis of Lemma~\ref{lem:criterion}.
Recall that $\cK$ consists of the translates of
\[
 U=h_0\,h_1\,t_{10}\,u_{00}\,u_{02},
 \qquad
 V=h_0\,t_{10}\,t_{11}\,u_{00}\,u_{10}.
\]
For each $S\in\cK$ there are $19$ choices of $q\notin S$.
We will impose only strict inequalities that hold at $P^0$.
Since $P^0$ and $\cK$ are $G$-invariant, it suffices to verify these
inequalities for $S=U,V$. This leaves $2\cdot19=38$ pairs $(S,q)$.

There is a point to keep in mind here. The configuration $P^0$ itself
is not in general position. We check the inequalities at $P^0$ and
apply Lemma~\ref{lem:criterion} to nearby configurations in general
position. Those configurations need not have any symmetry.

\subsection{The first 33 pairs}\label{sec:star}
For $S=U,V$, write $q$ in affine coordinates with respect to $S$ as
\[
 q=\sum_{r\in S}\lambda_r r,\qquad \sum_{r\in S}\lambda_r=1.
\]
Since $U$ and $V$ are nondegenerate at $P^0$, the coefficients
$\lambda_r$ vary continuously with the configuration near $P^0$.
For a nearby configuration $P$ in general position, the Radon
partition of $C=S\cup\{q\}$ is 
\[
 C_-=\{q\}\cup\left\{r\in S\ \middle|\ \lambda_r<0\right\},
 \qquad
 C_+=\left\{r\in S\ \middle|\ \lambda_r>0\right\}.
\]
By Remark~\ref{rem:star} it suffices to find $W\in\cK$ with
$C_+\subseteq W$ and $W\not\subseteq C$.

In fact, we only need to identify two negative coefficients
among the $\lambda_r$ with $r\in S$. 
Suppose that $\lambda_r,\lambda_s<0$ for distinct $r,s\in S$ and
that $W\in\cK$ satisfies
\begin{equation}\label{eq:twopoints}
 S\cap W=S\setminus\{r,s\}.
\end{equation}
Then $C_+\subseteq W$. Moreover, $W$ has two vertices outside $S$,
so it cannot be contained in $S\cup\{q\}$, whatever the choice of $q$.

For $r\in S$, let $L_{S,r}(q)$ be the determinant obtained by replacing
$r$ by $q$ in the ordered five-tuple defining $d(S)$, without changing
the order. This convention also applies to the first vertex. 
For example, when $S=U$, the equations for the affine
coordinates of $q$ take the form
\[
 \begin{pmatrix}
  1&1&1&1&1\\
  h_0&h_1&t_{10}&u_{00}&u_{02}
 \end{pmatrix}
 \begin{pmatrix}
  \lambda_{h_0}\\
  \lambda_{h_1}\\
  \lambda_{t_{10}}\\
  \lambda_{u_{00}}\\
  \lambda_{u_{02}}
 \end{pmatrix}
 =
 \begin{pmatrix}
  1\\q
 \end{pmatrix},
\]
where the points are regarded as column vectors.
In both cases $S=U,V$, the determinant of the coefficient
matrix is $d(S)$. Thus Cramer's rule gives
\[
 \lambda_r=\frac{L_{S,r}(q)}{d(S)}
 \qquad (r\in S).
\]
Since $d(U)=-106$ and $d(V)=-18$ at $P^0$, we need only check that
$L_{S,r}(q)$ and $L_{S,s}(q)$ are positive.

\begin{table}[H]
\caption{The affine functions $L_{S,r}(q)=b_0+b_1x+b_2y+b_3z+b_4w$
at $P^0$, where $q=(x,y,z,w)$.}\label{tab:forms}
\centering\small
\begin{tabular}[t]{@{}|l|rrrrr|@{}}
\hline
\multicolumn{6}{|c|}{$S=U$}\\
\hline
$r$ & $b_0$ & $b_1$ & $b_2$ & $b_3$ & $b_4$\\
\hline
$h_0$ & $-320$ & $-28$ & $118$ & $42$ & $-30$\\
$h_1$ & $176$ & $26$ & $-102$ & $14$ & $-10$\\
$t_{10}$ & $-247$ & $-13$ & $104$ & $-7$ & $5$\\
$u_{00}$ & $304$ & $16$ & $-128$ & $-24$ & $2$\\
$u_{02}$ & $-19$ & $-1$ & $8$ & $-25$ & $33$\\
\hline
\end{tabular}\qquad
\begin{tabular}[t]{@{}|l|rrrrr|@{}}
\hline
\multicolumn{6}{|c|}{$S=V$}\\
\hline
$r$ & $b_0$ & $b_1$ & $b_2$ & $b_3$ & $b_4$\\
\hline
$h_0$ & $48$ & $12$ & $-42$ & $-6$ & $18$\\
$t_{10}$ & $176$ & $32$ & $-112$ & $-10$ & $24$\\
$t_{11}$ & $-11$ & $-2$ & $7$ & $4$ & $-6$\\
$u_{00}$ & $-39$ & $-12$ & $33$ & $6$ & $-18$\\
$u_{10}$ & $-192$ & $-30$ & $114$ & $6$ & $-18$\\
\hline
\end{tabular}
\end{table}

Table~\ref{tab:forms} gives the affine functions explicitly.
One can check each row simply by evaluating the function at the
five vertices of $S$. Its value is $d(S)$ at $r$ and zero at the
other four vertices.

For example, let $S=U$ and $q=t_{00}=(5,4,5,4)$. We have
\[
 L_{U,t_{10}}(q)=89,\qquad L_{U,u_{02}}(q)=15.
\]
Thus neither $t_{10}$ nor $u_{02}$ belongs to $C_+$ after a sufficiently
small perturbation into general position. The simplex
\[
 W=\sigma U=h_0\,h_1\,t_{11}\,u_{00}\,u_{01}
\]
contains the other three vertices of $U$ and has two vertices
outside $U$. This proves \eqref{eq:twopoints} in this case.
The same choice of $W$ works for $q=t_{01}$ and $q=u_{01}$.

The five pairs to be treated in Section~\ref{sec:triangles} are
\begin{equation}\label{eq:five}
 \begin{array}{ll}
 S=U, & q\in\{t_{02},u_{11},t_{11}\},\\
 S=V, & q\in\{v_2,t_{01}\}.
 \end{array}
\end{equation}
Table~\ref{tab:star} treats all the other pairs.
For each $S$, the remaining points are those outside $S$ after
excluding the preceding row for $S$ and the choices in \eqref{eq:five}.
The two minima are taken separately over the indicated choices of $q$.
In every row \eqref{eq:twopoints} follows by applying the indicated
element of $G$ to $U$ or $V$. Products act from right to left.

\begin{table}[H]
\caption{The $33$ pairs treated by Remark~\ref{rem:star}.
Here $L_r=L_{S,r}(q)$ and $L_s=L_{S,s}(q)$.}\label{tab:star}
\centering\footnotesize
\begin{tabular}{@{}|c|l|c|c|c|@{}}
\hline
$S$ & Choices of $q$ & $(r,s)$ & $(\min L_r,\min L_s)$ & $W$\\
\hline
$U$ & $t_{00},t_{01},u_{01}$ & $(t_{10},u_{02})$ & $(39,15)$ & $\sigma U = h_0\,h_1\,t_{11}\,u_{00}\,u_{01}$\\
$U$ & Remaining $13$ points & $(h_1,u_{00})$ & $(6,38)$ & $\sigma^2 V = h_0\,t_{10}\,t_{12}\,u_{02}\,u_{12}$\\
\hline
$V$ & $h_1,t_{00},t_{02},t_{12},u_{02},u_{12}$ & $(t_{11},u_{10})$ & $(3,72)$ & $U = h_0\,h_1\,t_{10}\,u_{00}\,u_{02}$\\
$V$ & Remaining $11$ points & $(h_0,t_{10})$ & $(6,22)$ & $\tau\sigma U = v_0\,v_1\,t_{11}\,u_{00}\,u_{10}$\\
\hline
\end{tabular}
\end{table}

\subsection{The remaining five pairs}\label{sec:triangles}
We now use Lemma~\ref{lem:criterion} directly. In each row of
Table~\ref{tab:triangles}, $X$ is a triangle on $S\cup\{q\}$ and $Y$
is a triangle of $W$. The triangles have no common vertex and
$W\not\subseteq S\cup\{q\}$. It remains to see that their relative
interiors meet and continue to meet under small perturbations.

\begin{table}[H]
\caption{Pairs of intersecting triangles for the five choices
in \eqref{eq:five}.}\label{tab:triangles}
\centering\footnotesize
\begin{tabular}{@{}|c|c|c|c|c|@{}}
\hline
$S$ & $q$ & $X$ & $Y$ & $W$\\
\hline
$U$ & $t_{02}$ & $h_0\,t_{02}\,u_{00}$ & $h_2\,t_{00}\,u_{02}$ & $\rho^2\sigma^2V = h_2\,t_{00}\,t_{02}\,u_{02}\,u_{22}$\\
$U$ & $u_{11}$ & $h_1\,t_{10}\,u_{11}$ & $h_0\,t_{11}\,u_{10}$ & $V = h_0\,t_{10}\,t_{11}\,u_{00}\,u_{10}$\\
$U$ & $t_{11}$ & $h_0\,t_{11}\,u_{02}$ & $t_{12}\,u_{01}\,u_{11}$ & $\sigma V = h_0\,t_{11}\,t_{12}\,u_{01}\,u_{11}$\\
$V$ & $v_2$ & $h_0\,v_2\,t_{11}$ & $v_1\,t_{02}\,t_{12}$ & $\tau\rho V = v_1\,t_{02}\,t_{12}\,u_{01}\,u_{02}$\\
$V$ & $t_{01}$ & $h_0\,t_{01}\,t_{11}$ & $h_1\,t_{12}\,u_{01}$ & $\sigma^2U = h_0\,h_1\,t_{12}\,u_{01}\,u_{02}$\\
\hline
\end{tabular}
\end{table}

Substituting the coordinates of $P^0$, we obtain the following
relations, in the order of the rows of Table~\ref{tab:triangles}.
\begin{align*}
 6h_0+29t_{02}+63u_{00} &= 3h_2+53t_{00}+42u_{02},\\
 6h_1+29t_{10}+63u_{11} &= 3h_0+53t_{11}+42u_{10},\\
 3h_0+11t_{11}+9u_{02} &= 8t_{12}+12u_{01}+3u_{11},\\
 21h_0+24v_2+21t_{11} &= 33v_1+17t_{02}+16t_{12},\\
 54h_0+42t_{01}+38t_{11} &= 24h_1+5t_{12}+105u_{01}.
\end{align*}
All coefficients are positive, and their sums on the two sides
of each equality agree. Dividing by the common sum gives a point
in $\ri(X)\cap\ri(Y)$.

To see why the intersection persists, omit the first point on the
left in each of the five displayed relations. The absolute values
of the determinants of the remaining five points are, respectively,
\[
 6,\qquad 6,\qquad 6,\qquad 315,\qquad 162.
\]
Thus the affine dependence in each case is unique up to scaling.
Normalizing the first coefficient to be one, we see that the other
coefficients vary continuously with the points and retain their
signs in a neighborhood of $P^0$.

\medskip

The inequalities in both subsections are strict. Taking all their
$G$-translates gives a single open neighborhood $\mathcal N$ of $P^0$
on which they hold simultaneously. Hence the intersection condition
of Lemma~\ref{lem:criterion} holds for every configuration in general
position in $\mathcal N$.

\section{Proofs of the main results}\label{sec:proofs}

\begin{proof}[Proof of Theorem~\ref{thm:main}]
Choose $\delta>0$ sufficiently small that $P^\delta\in\mathcal N$
and Proposition~\ref{prop:realization} applies.
Let $\cU$ be the set of configurations in general position in
$\mathcal N\cap\mathcal N_\delta$. This is a nonempty open set,
since the configurations in general position form a dense open
subset of $(\R^4)^{24}$.

For $P\in\cU$, Proposition~\ref{prop:realization} gives a full triangulation $T = T_P$ of $P$ containing $K$. By Section~\ref{sec:check} and
Lemma~\ref{lem:criterion}, every flip from \emph{any} triangulation
containing $K$ preserves $K$, and no regular triangulation contains
$K$. Since $K$ has vertex set $P$, every triangulation in the
component of $T$ is full. Thus this component is the same in both
graphs.

Finally, as for any finite point set, $P$ admits a full regular
triangulation, obtained by a sufficiently small generic perturbation
of the heights $\omega_p=\|p\|^2$ (cf.~\cite[p.~936]{San06}).
This triangulation lies outside the component of $T$, so both
graphs are disconnected.
\end{proof}

\begin{proof}[Proof of Corollary~\ref{cor:more}] 
The case $n=24$ is Theorem~\ref{thm:main}, so assume $n>24$.
We explain where to put the additional points. First evaluate the
affine functions of Table~\ref{tab:forms} at the origin. We obtain
\[
 \begin{aligned}
 (L_{U,h_1}(0),L_{U,u_{00}}(0))&=(176,304),\\
 (L_{V,h_0}(0),L_{V,t_{10}}(0))&=(48,176).
 \end{aligned}
\]
These are the pairs of functions used in the second and
fourth rows of Table~\ref{tab:star}. Since $G$ fixes the origin,
the same inequalities hold for all translates. By continuity they
hold for every additional point $q$ in a sufficiently small ball $B$
about the origin and all configurations of the original $24$ points
sufficiently close to $P^0$.

On $P^0$ the origin lies in the relative interior of the triangle
$h_0\,h_1\,h_2$, since $a_0+a_1+a_2=0$. Thus the interior of the
central simplex
\[
 S_0=h_0\,h_1\,h_2\,v_1\,v_2
\]
meets $B$. Choose a smaller open ball $B'$ whose closure is contained
in $B\cap\operatorname{int}\conv(S_0)$. This inclusion persists in
a neighborhood of $P^0$. Choosing $\delta$ small enough in the proof
of Theorem~\ref{thm:main}, we may restrict $\cU$ to a nonempty open
subset on which both this inclusion and the preceding inequalities hold.

Choose $n-24$ points in $B'$ so that the enlarged configuration is in
general position. Insert them successively by stellar subdivisions.
At each step the new point is in the interior of a single $4$-simplex
subdividing $S_0$, by general position. Since $S_0\notin\cK$, the
resulting full triangulation still contains $K$.

Let $P'$ denote the enlarged configuration.
Fix $S\in\cK$ and $q\in P'\setminus S$.
If $q$ is one of the original points,
the argument of Section~\ref{sec:check} still applies.
Otherwise, $q\in B'\subset B$, and the inequalities on $B$
allow us to apply Remark~\ref{rem:star} using the second
and fourth rows of Table~\ref{tab:star} and their
$G$-translates.
Thus Lemma~\ref{lem:criterion} applies to the enlarged
configuration as well. The argument with a full regular
triangulation proves both disconnectedness assertions.

Finally, the choices just made form a nonempty open set in
$(\R^4)^n$. Indeed, we take the product of the restricted open set
of original configurations with $(B')^{n-24}$ and impose general
position on the whole configuration.
\end{proof}

\appendix
\section{Boundary calculation and integer coordinates}\label{sec:app}

\subsection{Cancellation of the interior tetrahedra}\label{sec:boundary}
We give the calculation used in Section~\ref{sec:geometry}.
For an ordered simplex $s=(r_0,\ldots,r_4)$, let $[s]$ denote the
corresponding oriented simplex. We compute the boundary of the chain
\[
 \sum_{s\in\cT^0}\sgn(d(s))[s]
\]
on $P^0$. The summand is independent of the order chosen for $s$.

First consider the $249$ noncentral simplices. Table~\ref{tab:facets}
gives one representative of each orbit of their tetrahedral faces.
We denote the representative in position $m$ by $F_m$ and orient it
by the displayed order of its vertices.

\begin{table}[H]
\caption{Representatives of the tetrahedral face orbits of the
noncentral simplices.}\label{tab:facets}
\centering\small
\begin{tabular}[t]{@{}|r|c|@{}}
\hline
$m$ & $F_m$\\
\hline
1 & $h_0\,h_1\,v_0\,v_1$\\
2 & $h_0\,h_1\,v_0\,u_{10}$\\
3 & $h_0\,h_1\,v_0\,u_{11}$\\
4 & $h_0\,h_1\,t_{00}\,t_{01}$\\
5 & $h_0\,h_1\,t_{00}\,u_{00}$\\
6 & $h_0\,h_1\,t_{00}\,u_{02}$\\
7 & $h_0\,h_1\,t_{10}\,t_{11}$\\
8 & $h_0\,h_1\,t_{10}\,u_{00}$\\
9 & $h_0\,h_1\,t_{10}\,u_{02}$\\
10 & $h_0\,h_1\,t_{10}\,u_{10}$\\
11 & $h_0\,h_1\,t_{10}\,u_{12}$\\
12 & $h_0\,h_1\,u_{00}\,u_{01}$\\
13 & $h_0\,h_1\,u_{10}\,u_{11}$\\
\hline
\end{tabular}\quad
\begin{tabular}[t]{@{}|r|c|@{}}
\hline
$m$ & $F_m$\\
\hline
14 & $h_0\,v_0\,t_{11}\,u_{00}$\\
15 & $h_0\,v_0\,t_{11}\,u_{01}$\\
16 & $h_0\,v_0\,t_{11}\,u_{11}$\\
17 & $h_0\,v_0\,u_{00}\,u_{01}$\\
18 & $h_0\,v_0\,u_{01}\,u_{11}$\\
19 & $h_0\,t_{00}\,t_{01}\,t_{02}$\\
20 & $h_0\,t_{00}\,t_{01}\,t_{20}$\\
21 & $h_0\,t_{00}\,t_{01}\,u_{00}$\\
22 & $h_0\,t_{00}\,t_{01}\,u_{20}$\\
23 & $h_0\,t_{00}\,t_{20}\,t_{22}$\\
24 & $h_0\,t_{00}\,t_{20}\,u_{20}$\\
25 & $h_0\,t_{00}\,t_{20}\,u_{22}$\\
26 & $h_0\,t_{00}\,t_{22}\,u_{22}$\\
\hline
\end{tabular}\quad
\begin{tabular}[t]{@{}|r|c|@{}}
\hline
$m$ & $F_m$\\
\hline
27 & $h_0\,t_{00}\,u_{00}\,u_{02}$\\
28 & $h_0\,t_{00}\,u_{20}\,u_{22}$\\
29 & $h_0\,t_{10}\,t_{11}\,u_{00}$\\
30 & $h_0\,t_{10}\,t_{11}\,u_{10}$\\
31 & $h_0\,t_{10}\,u_{00}\,u_{02}$\\
32 & $h_0\,t_{10}\,u_{00}\,u_{10}$\\
33 & $h_0\,t_{10}\,u_{02}\,u_{12}$\\
34 & $h_0\,t_{10}\,u_{10}\,u_{12}$\\
35 & $h_0\,t_{20}\,t_{21}\,t_{22}$\\
36 & $h_0\,t_{20}\,t_{21}\,u_{20}$\\
37 & $h_0\,t_{20}\,u_{20}\,u_{22}$\\
38 & $t_{00}\,t_{01}\,t_{11}\,u_{00}$\\
39 & $t_{00}\,t_{01}\,u_{00}\,u_{20}$\\
\hline
\end{tabular}
\end{table}

To read the last five columns of Table~\ref{tab:cells}, omit $r_k$
from a row $s$, where $k=0,\ldots,4$. Move the resulting face by
an element of $G$ to its representative $F_m$.
Let $\pi$ put the four transported vertices in the displayed order of
$F_m$. The entry is the index $m$ with sign
\[
 \sgn(d(s))(-1)^k\sgn(\pi).
\]
Here we use that every element of $G$ has determinant one.

There are two exceptions. For $m=14,16$, the involution $\tau$ fixes
the face setwise and interchanges just $h_0$ and $v_0$ on that face.
Thus the two induced orientations cancel, and we record a zero.
For all other $m$, the stabilizer of $F_m$ preserves its orientation.
Indeed, the orbit lengths are $9$ for $m=1,14,16$, $6$ for $m=19,35$,
and $18$ otherwise. For $m=1$ the involution interchanges two pairs,
and for $m=19,35$ the stabilizer is cyclic of order three.

For example, omit $h_0$ from row $5$ and apply $\rho^2$. We obtain
\[
 h_1\,t_{00}\,u_{00}\,u_{02}
 \ \xmapsto{\ \rho^2\ }\ h_0\,t_{20}\,u_{20}\,u_{22}=F_{37}.
\]
The order is preserved, so the entry is $+37$. Omitting $t_{00}$ from row $10$
gives $F_{37}$ itself with the opposite sign. The two rows have
the same orbit length, so these contributions cancel.

In general, for a fixed $m$ we add the signs of the entries with
absolute value $m$, weighting each sign by the orbit length of its
row. Dividing by $\abs{G F_m}$ gives the coefficient at $F_m$,
since $G$ acts transitively on that orbit.
The nonzero totals are given below.
\[
\begin{array}{|c|rrrrr|}\hline
 m & 1&19&20&23&35\\
\hline
 \text{Weighted sum}&-9&6&-18&-18&-6\\
 \text{Coefficient at }F_m&-1&1&-1&-1&-1\\\hline
\end{array}
\]
Counting without signs gives one incidence at each tetrahedron in
these five orbits and two at every other tetrahedron, including
those in orbits $14$ and $16$.

It remains to add the three central simplices in \eqref{eq:central}.
In the order given there, their determinants are $1083$. The faces
containing $h_0\,h_1\,h_2$ cancel in pairs. The remaining nine
tetrahedra form orbit $1$ and each contributes $+1$ when transported
to the order of $F_1$. This cancels the first column of the array.
We are left with the $6+18+18+6=48$ tetrahedra in orbits
$19,20,23,35$, as claimed.

\subsection{An explicit configuration}

\begin{remark}[Independent computational verification]\label{rem:integer}
Table~\ref{tab:points} gives a configuration $P$ of $24$ lattice 
points 
satisfying the conclusions of Theorem~\ref{thm:main}. To obtain it
from $P^0$, multiply the coordinates of $t_{00},t_{11},t_{22}$ by
$106$ and those of the other points by $110$. Then change each
coordinate by at most three. The largest absolute value of a
coordinate in the resulting configuration is $553$.

Using the code in \cite{FSflip24}, we reconstructed $\cT$ and
$\cK$ and independently verified the following assertions
by exact integer arithmetic. 
All $\binom{24}{5}=42{,}504$ affine determinants are nonzero.
The $252$ simplices of $\cT$ form a full triangulation. The
normalized volume, computed both from these simplices and from
the $48$ facets of the convex hull, is
\[
 4!\,\vol_4(\conv(P))
   =\sum_{s\in\cT}\abs{d(s)}
   =4{,}360{,}027{,}001{,}882.
\]
Here we use $\cT$ after the changes in Section~\ref{sec:diagonals}.
We also checked the intersection condition for all $36\cdot19=684$
pairs $(S,q)$. Of these, $594$ are covered by Table~\ref{tab:star}
and its translates, and the other $90$ by Table~\ref{tab:triangles}
and its translates. The group elements here permute the labels.
The inequalities were checked separately for each translate in
the coordinates of Table~\ref{tab:points}.

Finally, $(0,0,0,1)$ lies in the interior of the central simplex
$h_0\,h_1\,h_2\,v_1\,v_2$ and satisfies the strict inequalities for
an additional point for all $36$ simplices of $\cK$. Thus the
construction in Corollary~\ref{cor:more} can be carried out in a
small ball about this point. None of these computations is used in
the proofs of Theorem~\ref{thm:main} or Corollary~\ref{cor:more}.
\end{remark}

\begin{table}[H]
\caption{An integer realization of the $24$ points.}\label{tab:points}
\centering\small
\begin{tabular}[t]{@{}|l|rrrr|@{}}
\hline
Point & $x$ & $y$ & $z$ & $w$\\
\hline
$h_0$ & $547$ & $332$ & $2$ & $-1$\\
$h_1$ & $-332$ & $220$ & $2$ & $3$\\
$h_2$ & $-218$ & $-550$ & $0$ & $2$\\
$v_0$ & $0$ & $0$ & $551$ & $327$\\
$v_1$ & $1$ & $-2$ & $-333$ & $223$\\
$v_2$ & $3$ & $0$ & $-222$ & $-547$\\
$t_{00}$ & $527$ & $421$ & $532$ & $421$\\
$t_{01}$ & $547$ & $438$ & $-440$ & $111$\\
$t_{02}$ & $547$ & $440$ & $-107$ & $-549$\\
$t_{10}$ & $-438$ & $112$ & $550$ & $440$\\
$t_{11}$ & $-423$ & $109$ & $-424$ & $108$\\
$t_{12}$ & $-442$ & $113$ & $-111$ & $-547$\\
\hline
\end{tabular}\qquad
\begin{tabular}[t]{@{}|l|rrrr|@{}}
\hline
Point & $x$ & $y$ & $z$ & $w$\\
\hline
$t_{20}$ & $-107$ & $-553$ & $548$ & $441$\\
$t_{21}$ & $-108$ & $-552$ & $-440$ & $110$\\
$t_{22}$ & $-109$ & $-531$ & $-109$ & $-531$\\
$u_{00}$ & $441$ & $333$ & $441$ & $333$\\
$u_{01}$ & $440$ & $328$ & $-333$ & $113$\\
$u_{02}$ & $438$ & $333$ & $-108$ & $-442$\\
$u_{10}$ & $-333$ & $113$ & $437$ & $327$\\
$u_{11}$ & $-332$ & $112$ & $-327$ & $110$\\
$u_{12}$ & $-330$ & $110$ & $-109$ & $-443$\\
$u_{20}$ & $-109$ & $-437$ & $437$ & $328$\\
$u_{21}$ & $-111$ & $-442$ & $-327$ & $107$\\
$u_{22}$ & $-107$ & $-437$ & $-109$ & $-439$\\
\hline
\end{tabular}
\end{table}


\begin{thebibliography}{DRS10}

\bibitem[DRS10]{DRS10}
J.~A.~De Loera, J.~Rambau, and F.~Santos,
\emph{Triangulations: Structures for Algorithms and Applications},
Algorithms and Computation in Mathematics, Vol.~25,
Springer-Verlag, Berlin, 2010.

\bibitem[FS25]{FS25} O.~Fujino and H.~Sato, 
\emph{On non-projective complete toric varieties}, Exp. Math. (2025), 1--28, published
online. DOI: 10.1080/10586458.2025.2536032.

\bibitem[FS26a]{FS26a}
O.~Fujino and H.~Sato, 
\emph{Projectivization of complete toric threefolds and flip graphs of tetrahedralizations}, 
preprint, 2026, \href{https://arxiv.org/abs/2612.36123}{arXiv:2612.36123}.

\bibitem[FS26b]{FS26b} 
O.~Fujino and H.~Sato, 
\emph{A complete sevenfold without elementary contractions}, 
preprint, 2026, \href{https://arxiv.org/abs/2612.36736}{arXiv:2612.36736}.


\bibitem[FS26c]{FS26}
O.~Fujino and H.~Sato,
\emph{A disconnected flip graph for $31$ points in $\R^4$ via toric fivefolds},
preprint, 2026,
\href{https://arxiv.org/abs/2612.36749}{arXiv:2612.36749}.

\bibitem[FS26d]{FSflip24}
O.~Fujino and H.~Sato,
\emph{Verification code for ``A disconnected flip graph for
$24$ points in general position in $\R^4$''},
Zenodo, version~1.0.0, 2026,
\href{https://doi.org/10.5281/zenodo.25687521}
{doi:10.5281/zenodo.25687521}.

\bibitem[San00]{San00}
F.~Santos,
\emph{Triangulations with very few geometric bistellar neighbors},
Discrete Comput. Geom. \textbf{23} (2000), no.~1, 15--33.

\bibitem[San05]{San05}
F.~Santos,
\emph{Non-connected toric Hilbert schemes},
Math. Ann. \textbf{332} (2005), no.~3, 645--665.

\bibitem[San06]{San06}
F.~Santos,
\emph{Geometric bistellar flips: the setting, the context and a construction},
Proceedings of the International Congress of Mathematicians
(Madrid, 2006), Vol.~III, Eur. Math. Soc., Z\"urich, 2006, 931--962,
\href{https://arxiv.org/abs/math/0601746}{arXiv:math/0601746}.

\bibitem[Sea26]{Sea26}
J.~W.~G.~Seamons,
\emph{Disconnected geometric flip graphs in four-dimensional general position},
Zenodo, 2026,
\href{https://doi.org/10.5281/zenodo.25048292}{doi:10.5281/zenodo.25048292}.

\end{thebibliography}
\end{document}